\documentclass[11pt,a4paper]{article}
\usepackage[T1]{fontenc}
\usepackage{lmodern}
\usepackage{amsmath,amssymb,amsthm,mathtools}
\usepackage{microtype}
\usepackage[hmargin=29mm,top=26mm,bottom=28mm]{geometry}
\usepackage[hidelinks]{hyperref}
\usepackage{comment}
\hypersetup{pdftitle={Right Triangles in Polynomial Orbits},pdfauthor={t888},pdflang={en}}
\theoremstyle{plain}
\newtheorem{definition}{Definition}
\newtheorem*{definition*}{Definition}
\newtheorem{theorem}[definition]{Theorem}
\newtheorem*{theorem*}{Theorem}
\newtheorem{lemma}[definition]{Lemma}
\newtheorem{proposition}[definition]{Proposition}

\newtheorem{corollary}[definition]{Corollary}

\newtheorem*{claim}{Claim}

\theoremstyle{definition}
\newtheorem{remark}[definition]{Remark}
\newtheorem{example}[definition]{Example}

\newcommand{\circledtext}[1]{\leavevmode\raise0.2ex\hbox{\textcircled{\scriptsize #1}}}

\title{Right Triangles in Polynomial Orbits}
\author{Hayato Matsumoto}
\date{December 27, 2026}

\begin{document}
\maketitle
\begin{abstract}
We study the relation between integer orbits of polynomials and Pythagorean triples. Let $f\colon\mathbb Z\to\mathbb Z$ preserve congruences and let $a$ be an integer. We prove that $|f^n(a)|,|f^{n+1}(a)|,|f^{n+2}(a)|$ are the side lengths of a right triangle for at most two nonnegative integers $n$. We determine exactly when this happens twice. The two times are eight steps apart, and the two right triangles are congruent with side ratio $3:4:5$. For an affine map with integer coefficients, at most four starting values give a right triangle. We use a Pell equation to describe when this bound is reached. For integer-valued polynomials, we can choose any starting value and any positive number of occurrences, even in a strictly increasing orbit in which no two right triangles are similar. Finally, we study the connection with the classical congruent number problem. For an odd prime $p$, we show that a right triangle whose area is $p$ times a perfect square can occur in an orbit of a congruence-preserving map if and only if $p=5$ or $p=29$. Moreover, in each case, the similarity class of the right triangle is uniquely determined.
\end{abstract}

\section{Introduction}

This work was motivated by the study of triangles with Fibonacci side lengths by B\'erczes et al.~\cite{fibonacci}. We study the relation between polynomial orbits and Pythagorean triples. We begin with a simple question.
\begin{center}
How often can a right triangle occur in one orbit of a polynomial with integer coefficients?
\end{center}
A \emph{Pythagorean triple} is a triple of positive integers that are the side lengths of a right triangle. The hypotenuse may come in any position. We exclude triples containing zero. For a map $f\colon\mathbb Z\to\mathbb Z$ and an integer $a$, consider the orbit starting at $a$.
\begin{align*}
a\overset{f}{\longmapsto}f(a)
\overset{f}{\longmapsto}f^2(a)
\overset{f}{\longmapsto}\cdots
\end{align*}
Here $f^n$ means that we apply $f$ a total of $n$ times, and $f^0$ is the identity map. For a nonnegative integer $n$, we say that a right triangle occurs in the orbit of $f$ at time $n$ if
\begin{align*}
(|f^n(a)|,|f^{n+1}(a)|,|f^{n+2}(a)|)
\end{align*}
is a Pythagorean triple.

For example, let $f(x)=x+1$ and $g(x)=8x-139$. Then
\begin{align*}
3\overset{f}{\longmapsto}4\overset{f}{\longmapsto}5,\qquad
20\overset{g}{\longmapsto}21\overset{g}{\longmapsto}29.
\end{align*}
Thus $(3,4,5)$ and $(20,21,29)$ can each occur as the first three terms of an orbit of a polynomial with integer coefficients. Yet no single orbit of such a polynomial can contain both triples. In fact, we show that all right triangles in one orbit are congruent.

How often can the same right triangle occur? Consider the orbit of $-5$ under $f(x)=x+1$.
\begin{align*}
-5\longmapsto-4\longmapsto-3\longmapsto\cdots
\longmapsto0\longmapsto\cdots
\longmapsto3\longmapsto4\longmapsto5
\end{align*}
The same right triangle occurs at times 0 and 8. Thus a right triangle can occur at least twice in one orbit. Our main result shows that it can occur at most twice. Whenever it occurs twice, the two times are eight steps apart, just as in this example.

The following property of polynomials with integer coefficients plays a key role.

\begin{definition}
A map $f\colon\mathbb Z\to\mathbb Z$ is called a \textbf{congruence-preserving map} \cite{congruence-preservation} if
\begin{align*}
(x-y)\mid(f(x)-f(y))
\end{align*}
for all distinct integers $x,y$.
\end{definition}

\begin{remark}
This condition is equivalent to the following statement. For every positive integer $m$ and all integers $x,y$,
\begin{align*}
x\equiv y\pmod m\quad\Longrightarrow\quad f(x)\equiv f(y)\pmod m
\end{align*}
In particular, every polynomial with integer coefficients preserves congruences.
\end{remark}

Our first main result bounds the number of occurrences for all congruence-preserving maps, including polynomials with integer coefficients.

\medskip
\noindent\textbf{Main theorem 1 (Theorem~\ref{thm:two-occurrences}).}

Let $f\colon\mathbb Z\to\mathbb Z$ preserve congruences. For every integer $a$, a right triangle occurs at most twice in the orbit of $a$ under $f$. It occurs exactly twice if and only if
\begin{align*}
f^{r+i}(a)=(i-5)d\qquad(0\leq i\leq10)
\end{align*}
for some nonnegative integer $r$ and some nonzero integer $d$.

Thus the two times are always eight steps apart. The eleven terms starting at the first occurrence form an arithmetic progression with zero in the middle. In particular, the two right triangles are congruent and have side ratio $3:4:5$.

The proof uses divisibility relations between differences of consecutive terms. This result also lets us find all polynomials with integer coefficients that have an orbit with two occurrences. In particular, we show that their degrees are either 1 or at least 10.

\medskip

In Main theorem 1, we fixed both the map and the starting value and studied the times when right triangles occur. We can also fix the map and ask which starting values give a right triangle at time 0. For affine maps with integer coefficients, this question reduces to a Pell equation.

\medskip
\noindent\textbf{Main theorem 2 (Theorem~\ref{thm:affine-absolute}).}

Let $f(x)=kx+\ell\in\mathbb Z[x]$. At most four integers $a$ make $(|a|,|f(a)|,|f^2(a)|)$ a Pythagorean triple. For a given $k$, some integer $\ell$ gives \textbf{exactly} four such integers $a$ if and only if the Pell equation
\begin{align*}
r^2-2t^2=-1
\end{align*}
has a positive integer solution $(r,t)$ with $r>1$ such that
\begin{align*}
k=r^2\qquad\text{or}\qquad k=-r^2-1
\end{align*}
There are infinitely many such slopes. In the order of increasing absolute value, they begin with $49,-50,1681,-1682,\ldots$.

\medskip

Main theorem 1 relies on the fact that polynomials with integer coefficients preserve congruences. We now allow rational coefficients and require only that the polynomial take integer values at all integers. For these integer-valued polynomials, the answer changes.

\medskip
\noindent\textbf{Main theorem 3 (Theorem~\ref{thm:integer-valued}).}

For every integer $a$ and every positive integer $N$, there is an integer-valued polynomial $F$ such that the orbit of $a$ under $F$ is strictly increasing and contains exactly $N$ right triangles. No two of these right triangles are similar.

Thus polynomials with integer coefficients allow at most two occurrences. For integer-valued polynomials, we can choose the number of occurrences even when the starting value is fixed.

\medskip

Finally, in Section~6, we focus on the areas of right triangles and study their connection with the classical congruent number problem. In particular, for an odd prime $p$, we show that a right triangle whose area is $p$ times a perfect square can occur in an orbit of a congruence-preserving map if and only if $p=5$ or $p=29$. In each case, the similarity class of the right triangle is uniquely determined.

\section*{Acknowledgments}
I first thought of this problem while preparing a talk for the Yokokoku Danwa$\chi$ 2027, to be held in January 2027. I thank the organizers of the Seminar of Physics and Mathematics for the opportunity to speak. I am grateful to my advisor, Yu Yasufuku, for his guidance and for his many helpful suggestions on the manuscript. I also thank Kazuki Tomiyama for his comments on the connection with congruent numbers.

\section{Realizing an ordered Pythagorean triple}
In this section, we find exactly when a polynomial with integer coefficients realizes $a\longmapsto b\longmapsto c$ for a given Pythagorean triple $(a,b,c)$.

\begin{lemma}\label{lem:two-differences}
Let $a,b,c$ be integers such that $(|a|,|b|,|c|)$ is a Pythagorean triple. Then
\begin{align*}
\gcd(a,b)=\gcd(b,c)=\gcd(c,a)=\gcd(|b-a|,|c-b|)=\gcd(a,b,c).
\end{align*}
\end{lemma}
\begin{proof}
Put $g=\gcd(a,b,c)$ and $(A,B,C)=(\frac ag,\frac bg,\frac cg)$. If a prime divides two of $A,B,C$, it divides the third. This is impossible since $\gcd(A,B,C)=1$. Thus each pair has greatest common divisor 1.

Now suppose a prime $p$ divides both $B-A$ and $C-B$. Then $A\equiv B\equiv C\pmod p$. Whichever side is the hypotenuse, we have $A^2+A^2\equiv A^2\pmod p$. Thus $p$ divides $A$, and hence also $B$ and $C$. This is again impossible. Multiplying back by $g$ gives all the equalities.
\end{proof}

\begin{proposition}\label{prop:realization}
Let $a,b,c$ be integers such that $(|a|,|b|,|c|)$ is a Pythagorean triple. Then there exists a congruence-preserving map $f\colon\mathbb Z\to\mathbb Z$ that realizes $a\longmapsto b\longmapsto c$ if and only if
\begin{align*}
|b-a|=\gcd(a,b,c).
\end{align*}
\end{proposition}

\begin{proof}
Suppose that a congruence-preserving map $f$ realizes $a\longmapsto b\longmapsto c$. Then $(b-a)\mid(c-b)$. By Lemma~\ref{lem:two-differences}, this is equivalent to $|b-a|=\gcd(a,b,c)$.

Conversely, suppose that $|b-a|=\gcd(a,b,c)$. Then
\begin{align*}
f(x)=b+\frac{c-b}{b-a}(x-a)
\end{align*}
is a polynomial with integer coefficients and hence preserves congruences. Moreover, $f(a)=b$ and $f(b)=c$.
\end{proof}

\begin{remark}
Let $f$ be the affine map constructed in the proof of Proposition~\ref{prop:realization}.
For any congruence-preserving map $G\colon\mathbb Z\to\mathbb Z$, the map
\begin{align*}
F(x)\coloneqq f(x)+(x-a)(x-b)G(x)
\end{align*}
also preserves congruences and realizes $a\longmapsto b\longmapsto c$.
\end{remark}

\begin{proposition}\label{prop:families}
The Pythagorean triples which occur in an orbit of some congruence-preserving $f$ are exactly the positive integer multiples of the following triples:
\begin{enumerate}\renewcommand{\labelenumi}{(\theenumi)}
\item $(u,u+1,w)$, where
\begin{align*}
(2u+1)+w\sqrt2=(1+\sqrt2)^{2j+1},\qquad j\geq1.
\end{align*}
The first three triples in increasing order are $(3,4,5)$, $(20,21,29)$ and $(119,120,169)$.
\item $(v,v+1,u)$, where $u=2t+1$, $v=2t(t+1)$ and $t$ is a positive integer.
\end{enumerate}
\end{proposition}
\begin{proof}
Divide the three entries by their greatest common divisor $g$ and list the results in increasing order as $u<v<w$. By Proposition~\ref{prop:realization}, the first two entries before sorting differ by 1. They cannot be $u$ and $w$, since $v$ lies between them.

If $v=u+1$, the Pythagorean identity gives
\begin{align*}
u^2+(u+1)^2=w^2\quad\Longleftrightarrow\quad (2u+1)^2-2w^2=-1.
\end{align*}
The positive solutions of $X^2-2Y^2=-1$ are given by $X+Y\sqrt2=(1+\sqrt2)^{2j+1}$ for $j\geq0$. We omit $j=0$, since it gives $u=0$.

If $w=v+1$, then $u^2=(v+1)^2-v^2=2v+1$. Thus $u=2t+1$ for some $t\geq1$, and $v=2t(t+1)$.

Conversely, each listed triple satisfies the Pythagorean identity. Its first two entries differ by 1, so the three entries have greatest common divisor 1. After multiplication by $g$, both the absolute difference and the greatest common divisor equal $g$. Proposition~\ref{prop:realization} applies.
\end{proof}

\section{The number of occurrences in one orbit}

In the previous section, we found exactly when a given Pythagorean triple can occur in an orbit of a congruence-preserving map. We now ask whether several Pythagorean triples can occur in one orbit of a congruence-preserving map.

We focus on the differences between consecutive terms,
\begin{align*}
d_i\coloneqq f^{i+1}(a)-f^i(a).
\end{align*}
If $f$ preserves congruences, then $d_i\mid d_{i+1}$ for every nonnegative integer $i$. Thus a right triangle at a given time places divisibility conditions on the earlier terms, as follows.

\begin{lemma}\label{lem:backward}
Let $f\colon\mathbb Z\to\mathbb Z$ preserve congruences and let $a\in\mathbb Z$. Suppose that 
\begin{align*}
(|f^m(a)|,|f^{m+1}(a)|,|f^{m+2}(a)|)
\end{align*}
 is a Pythagorean triple for some nonnegative integer $m$. Put $d_i\coloneqq f^{i+1}(a)-f^i(a)$. Then for $0\leq i\leq m$,
\begin{align*}
d_i\neq0,\qquad d_i\mid d_{i+1},\qquad d_i\mid f^i(a).
\end{align*}
\end{lemma}
\begin{proof}
If $d_i=0$ for some $0\leq i\leq m$, then $f^i(a)$ is a fixed point of $f$. Hence
$f^m(a)=f^{m+1}(a)=f^{m+2}(a)$, a contradiction. Since $f$ preserves congruences, $d_i\mid d_{i+1}$. Lemma~\ref{lem:two-differences} gives
\begin{align*}
|d_m|=\gcd(|d_m|,|d_{m+1}|)=\gcd(f^m(a),f^{m+1}(a),f^{m+2}(a)).
\end{align*}
In particular, $d_m\mid f^m(a)$.

Let $0\leq i<m$ and suppose $d_{i+1}\mid f^{i+1}(a)$. Since $d_i\mid d_{i+1}$, we have $d_i\mid f^{i+1}(a)$. Thus $d_i$ divides $f^{i+1}(a)-d_i=f^i(a)$. The result follows by induction backwards from $m$.
\end{proof}

We are now ready to prove main theorem 1.

\begin{theorem}\label{thm:two-occurrences}
Let $f\colon\mathbb Z\to\mathbb Z$ preserve congruences and let $a\in\mathbb Z$. There are at most two nonnegative integers $n$ for which
\begin{align*}
|f^n(a)|,\quad |f^{n+1}(a)|,\quad |f^{n+2}(a)|
\end{align*}
are the side lengths of a right triangle.

There are exactly two such integers if and only if there are integers $r\geq0$ and $d\neq0$ such that
\begin{align*}
f^{r+i}(a)=(i-5)d\qquad(0\leq i\leq10).
\end{align*}
In this case, the two times are $r$ and $r+8$.
\end{theorem}

\begin{proof}
Suppose a right triangle occurs at times $n_0$ and $n_1$ in the orbit of an integer $a_0$, where $0\leq n_0<n_1$. Put $a\coloneqq f^{n_0}(a_0)$ and $m\coloneqq n_1-n_0$. Then
\begin{align*}
(|a|,|f(a)|,|f^2(a)|),\qquad(|f^m(a)|,|f^{m+1}(a)|,|f^{m+2}(a)|)
\end{align*}
are both Pythagorean triples. In each triple the three lengths are distinct. Indeed, if two sides were equal, the ratio of the hypotenuse to a leg would be $\sqrt2$.

Put $d_i\coloneqq f^{i+1}(a)-f^i(a)$ for $0\leq i\leq m+1$. Applying Lemma~\ref{lem:backward} at time $m$ gives
\begin{align*}
&d_0\mid d_1\mid\cdots\mid d_{m+1},\\
&d_i\neq0,\qquad d_i\mid f^i(a)\qquad (0\leq i\leq m).
\end{align*}
Since $d_{m+1}\neq0$, we have $|d_0|\leq|d_1|\leq\cdots\leq|d_{m+1}|$. If two consecutive differences have equal absolute values, they also have the same sign. Indeed, $d_{i+1}=-d_i$ would give $f^{i+2}(a)=f^i(a)$. Applying $f^{m-i}$ to both sides would give $f^{m+2}(a)=f^m(a)$, contrary to the fact that the three lengths in the second triple are distinct.

We have $d_1\mid f(a)$, so $d_1$ also divides $f^2(a)=f(a)+d_1$. By Lemma~\ref{lem:two-differences}, $\gcd(f(a),f^2(a))=\gcd(a,f(a),f^2(a))$. Thus $d_1\mid a$, so $d_1$ divides $f(a)-a=d_0$. Since $d_0\mid d_1$ as well, we get $|d_0|=|d_1|$. The argument above gives $d_0=d_1$. Thus $a,f(a),f^2(a)$ form an arithmetic progression with common difference $d_0$.

Put $A\coloneqq\frac{a}{d_0}$. Since $d_0\mid a$, $A$ is an integer and
\begin{align*}
(a,f(a),f^2(a))=(d_0A,d_0(A+1),d_0(A+2)).
\end{align*}
The consecutive integers $A,A+1,A+2$ are all nonzero, so they have the same sign. Their absolute values in increasing order are $u,u+1,u+2$ for some positive integer $u$. By the Pythagorean identity,
\begin{align*}
0=u^2+(u+1)^2-(u+2)^2=(u-3)(u+1)
\end{align*}
so $u=3$. Hence $A\in\{3,-5\}$.

We now prove the following claim.
\begin{claim}
$d_{m+1}=d_0.$
\end{claim}
\begin{proof}
Since $d_0\mid a$ and $d_0\mid d_i$, every term from $a$ to $f^{m+2}(a)$ is divisible by $d_0$. Put
\begin{align*}
(x,y,z)\coloneqq\left(\frac{f^m(a)}{d_0},\frac{f^{m+1}(a)}{d_0},\frac{f^{m+2}(a)}{d_0}\right)
\end{align*}
Then $(|x|,|y|,|z|)$ is a Pythagorean triple. Since $f^2(a)-a=2d_0$ and $f$ preserves congruences, for each $i\geq0$ we have
\begin{align*}
f^i(a)\equiv f^{i+2}(a)\pmod{2|d_0|}.
\end{align*}
Since $\frac{a}{d_0}=A\in\{3,-5\}$ is odd and $\frac{f(a)}{d_0}=A+1\in\{4,-4\}$ is even, the terms $\frac{f^i(a)}{d_0}$ alternate between odd and even. The Pythagorean identity gives
\begin{align*}
x+y+z\equiv x^2+y^2+z^2\equiv0\pmod2
\end{align*}
so $x,z$ are odd and $y$ is even.

Since $x^2+z^2\equiv2\pmod4$, $|y|$ cannot be the hypotenuse. The square of every odd integer is 1 modulo 8. Thus $y^2=|x^2-z^2|\equiv0\pmod8$, so $4\mid y$.

Suppose $d_{m+1}\neq d_0$. By Lemma~\ref{lem:backward}, $d_m\mid f^m(a)$. Hence $y-x\mid x$, so $y-x\mid y$ as well. Thus
\begin{align*}
|x|\leq|y|+|y-x|\leq2|y|.
\end{align*}
By the triangle inequality, $|z|<|x|+|y|\leq3|y|$. Hence
\begin{align*}
|z-y-1|\leq|z|+|y|+1<4|y|+1.\tag{$1$}\label{eq:upper-bound}
\end{align*}

On the other hand, $F(t)\coloneqq f(t)-t$ also preserves congruences, and
\begin{alignat*}{4}
&F(d_0A)&&=F(a)&&=d_0,\\
&F(d_0(A+1))&&=F(f(a))&&=d_1&&=d_0,\\
&F(d_0y)&&=F(f^{m+1}(a))&&=d_{m+1}&&=d_0(z-y).
\end{alignat*}
By assumption, $F(d_0y)=d_{m+1}\neq d_0=F(d_0A)=F(d_0(A+1))$. Thus $y\notin\{A,A+1\}$. Since $F$ preserves congruences,
\begin{align*}
d_0(y-A)&\mid d_0(z-y-1),\\
d_0(y-A-1)&\mid d_0(z-y-1).
\end{align*}
Since $y-A$ and $y-A-1$ are relatively prime, we get
\begin{align*}
(y-A)(y-A-1)\mid z-y-1.
\end{align*}
Since $d_{m+1}\neq d_0$, we have $z-y-1\neq0$. Together with \eqref{eq:upper-bound}, this gives
\begin{align*}
|(y-A)(y-A-1)|\leq|z-y-1|<4|y|+1
\tag{$2$}\label{eq:lower-bound}
\end{align*}

If $|y|\geq12$, then $A\in\{3,-5\}$ gives
\begin{align*}
|(y-A)(y-A-1)|\geq(|y|-5)(|y|-4)>4|y|+1
\end{align*}
which contradicts \eqref{eq:lower-bound}. Since $4\mid y$ and $y\neq0$, only $|y|=4$ and $|y|=8$ remain.

\begin{enumerate}\renewcommand{\labelenumi}{(\roman{enumi})}
\item Suppose $|y|=4$. Since $A+1\in\{4,-4\}$ and $y\neq A+1$, we have $y=-(A+1)$. But for both $A=3$ and $A=-5$,
\begin{align*}
|(y-A)(y-A-1)|>4|y|+1
\end{align*}
which contradicts \eqref{eq:lower-bound}.
\item Suppose $|y|=8$. Since $y-x$ is odd and divides $y$, $|y-x|=1$. Hence $|x|=7$ or 9. By the Pythagorean identity,
\begin{align*}
z^2=x^2+y^2\qquad\text{or}\qquad z^2=|x^2-y^2|
\end{align*}
so $z^2\in\{15,17,113,145\}$. None of these numbers is a square.
\end{enumerate}

This proves $d_{m+1}=d_0$.

\end{proof}

\noindent\textit{Continuation of the proof of Theorem~\ref{thm:two-occurrences}.}

We now have
\begin{align*}
|d_0|\leq|d_1|\leq\cdots\leq|d_{m+1}|=|d_0|
\end{align*}
Thus equality holds throughout. As shown above, consecutive differences with equal absolute values have the same sign. Hence $d_0=d_1=\cdots=d_{m+1}$, so
\begin{align*}
f^i(a)=(A+i)d_0\qquad(0\leq i\leq m+2).
\end{align*}
In particular,
\begin{align*}
(f^m(a),f^{m+1}(a),f^{m+2}(a))=(d_0(A+m),d_0(A+m+1),d_0(A+m+2))
\end{align*}
The same argument as for the first three terms gives $A+m\in\{3,-5\}$. Since $A\in\{3,-5\}$ and $m>0$, we get $(A,m)=(-5,8)$. For the original starting value $a_0$, this gives
\begin{align*}
f^{n_0+i}(a_0)=(i-5)d_0\qquad(0\leq i\leq10).
\end{align*}

Thus any two times when a right triangle occurs differ by 8. There can be at most two such times. This also proves necessity.

Conversely, suppose that for some integers $r\geq0$ and $d\neq0$,
\begin{align*}
f^{r+i}(a)=(i-5)d\qquad(0\leq i\leq10)
\end{align*}
Then
\begin{align*}
(|f^r(a)|,|f^{r+1}(a)|,|f^{r+2}(a)|)&=(5|d|,4|d|,3|d|),\\
(|f^{r+8}(a)|,|f^{r+9}(a)|,|f^{r+10}(a)|)&=(3|d|,4|d|,5|d|)
\end{align*}
so a right triangle occurs at times $r$ and $r+8$. This proves sufficiency.
\end{proof}
\begin{remark}
By Theorem~\ref{thm:two-occurrences}, if a right triangle occurs twice in one orbit, the two Pythagorean triples have the form
\begin{align*}
(5|d|,4|d|,3|d|),\qquad(3|d|,4|d|,5|d|)
\end{align*}
for some nonzero integer $d$. The right triangles are congruent and have side ratio $3:4:5$.
\end{remark}

\begin{corollary}\label{thm:one-occurrence}
Let $f\colon\mathbb Z\to\mathbb Z$ preserve congruences and let $a\in\mathbb Z$.
There is at most one nonnegative integer $n$ for which
$f^n(a),f^{n+1}(a),f^{n+2}(a)$ are the side lengths of a right triangle.
\end{corollary}
\begin{proof}
Suppose a right triangle occurs at two different times.
By Theorem~\ref{thm:two-occurrences}, the terms at these times are
\begin{align*}
(-5d,-4d,-3d),\qquad(3d,4d,5d)
\end{align*}
for some nonzero integer $d$. All three terms in one of these triples are negative, a contradiction.
\end{proof}
\begin{example}
For $f(x)=x+1$, the orbit $3\longmapsto4\longmapsto5\longmapsto\cdots$ gives a right triangle at time 0. For every integer $d\geq2$, the orbit of 3 under $f(x)=x+1+x^{d-2}(x-3)(x-4)$ also begins $3\longmapsto4\longmapsto5$ and gives a right triangle at time 0. Thus the bound in Corollary~\ref{thm:one-occurrence} is sharp for every positive degree.
\end{example}
We next use Theorem~\ref{thm:two-occurrences} to find all congruence-preserving polynomials with rational coefficients that have an orbit in which a right triangle occurs exactly twice when we take absolute values.

\begin{theorem}\label{thm:polynomial-classification}
Let $f\in\mathbb Q[x]$ define a congruence-preserving map $f\colon\mathbb Z\to\mathbb Z$. The following conditions are equivalent.
\begin{enumerate}\renewcommand{\labelenumi}{(\theenumi)}
\item For some integer $a$, the triple $(|f^n(a)|,|f^{n+1}(a)|,|f^{n+2}(a)|)$ is a Pythagorean triple for exactly two nonnegative integers $n$.
\item For some nonzero integer $d$ and some $G\in\mathbb Q[x]$,
\begin{align*}
f(x)=x+d+G(x)\prod_{j=-5}^{4}(x-jd).
\end{align*}
\end{enumerate}
\end{theorem}

\begin{proof}
(1)$\Rightarrow$(2).
By Theorem~\ref{thm:two-occurrences}, there is a nonzero integer $d$ such that
\begin{align*}
f(jd)=(j+1)d\qquad(-5\leq j\leq4).
\end{align*}
Thus the polynomial $f(x)-x-d$ has the ten distinct roots
\begin{align*}
-5d,-4d,-3d,-2d,-d,0,d,2d,3d,4d
\end{align*}
By the factor theorem, there is a polynomial $G\in\mathbb Q[x]$ such that
\begin{align*}
f(x)-x-d=G(x)\prod_{j=-5}^{4}(x-jd).
\end{align*}
\smallskip
(2)$\Rightarrow$(1).
Since $f(jd)=(j+1)d$ for each integer $-5\leq j\leq4$, starting at $a=-5d$ gives
\begin{align*}
f^i(a)=(i-5)d\qquad(0\leq i\leq10)
\end{align*}
The result follows from Theorem~\ref{thm:two-occurrences}.
\end{proof}

\begin{corollary}\label{cor:degree-ten}
Let $f\in\mathbb Q[x]$ satisfy $1\leq\deg(f)\leq9$, and suppose it defines a congruence-preserving map from $\mathbb Z$ to $\mathbb Z$. For an integer $a$, the triple 
\begin{align*}
(|f^n(a)|,|f^{n+1}(a)|,|f^{n+2}(a)|)
\end{align*}
 is a Pythagorean triple for exactly two nonnegative integers $n$ if and only if there are integers $d\neq0$ and $j\leq-5$ such that
\begin{align*}
f(x)=x+d,\qquad a=jd.
\end{align*}
For each integer $k\geq10$, there is a polynomial of degree $k$ with integer coefficients that has an orbit with exactly two occurrences.
\end{corollary}
\begin{proof}
Suppose a right triangle occurs twice. If $G\neq0$ in Theorem~\ref{thm:polynomial-classification}(2), then
\begin{align*}
\deg f=10+\deg G\geq10
\end{align*}
so we must have $G=0$. Hence $f(x)=x+d$. By Theorem~\ref{thm:two-occurrences}, there is an integer $r\geq0$ such that
\begin{align*}
f^r(a)=a+rd=-5d
\end{align*}
Taking $j\coloneqq-5-r$ gives $a=jd$ with $j\leq-5$.

Conversely, suppose $f(x)=x+d$ and $a=jd$ with $j\leq-5$. Then $r\coloneqq-5-j\geq0$ and
\begin{align*}
f^{r+i}(a)=(j+r+i)d=(i-5)d\qquad(0\leq i\leq10)
\end{align*}
Theorem~\ref{thm:two-occurrences} gives the desired conclusion.

Finally, for any integer $k\geq10$, take
\begin{align*}
f(x)=x+1+x^{k-10}\prod_{j=-5}^{4}(x-j)
\end{align*}
Then $\deg f=k$. Starting at $a=-5$, we get right triangles at times 0 and 8.
\end{proof}

\begin{example}
For $f(x)=x+1$ and starting value $-5$, we get the orbit
\begin{align*}
-5\longmapsto-4\longmapsto-3\longmapsto-2
\longmapsto-1\longmapsto0\longmapsto1
\longmapsto2\longmapsto3\longmapsto4
\longmapsto5\longmapsto\cdots.
\end{align*}
At times 0 and 8, the absolute values are $(5,4,3)$ and $(3,4,5)$, respectively. Thus the bound in Theorem~\ref{thm:two-occurrences} is sharp.
\end{example}
\begin{example}
Define $f\colon\mathbb Z\to\mathbb Z$ by
\begin{align*}
f(x)&=x+1+\sum_{n=5}^{\infty}x\prod_{j=1}^{n}(x^2-j^2)\\
&=x+1+x(x^2-1)(x^2-4)\cdots(x^2-25)+x(x^2-1)(x^2-4)\cdots(x^2-36)+\cdots.
\end{align*}
For every integer $x$, if $n\geq|x|$, then
\begin{align*}
x\prod_{j=1}^{n}(x^2-j^2)=0
\end{align*}
Thus the infinite sum reduces to a finite sum at each integer $x$, so $f\colon\mathbb Z\to\mathbb Z$ is well defined. Moreover, for any integers $x,y$, by truncating the above infinite sum at a sufficiently large $n$, we obtain a polynomial $P\in\mathbb Z[X]$ such that $f(x)=P(x)$ and $f(y)=P(y)$. Hence $f$ preserves congruences. Note that $f$ is neither a polynomial with rational coefficients nor a formal power series. Indeed, the coefficient of $x$ in this expression would be $1+\sum_{n=5}^{\infty}(-1)^n(n!)^2$. For each integer $-5\leq x\leq5$, we have $f(x)=x+1$, so we get the orbit
\begin{align*}
-5\longmapsto-4\longmapsto-3\longmapsto\cdots
\longmapsto0\longmapsto\cdots
\longmapsto3\longmapsto4\longmapsto5.
\end{align*}
Thus a right triangle occurs exactly twice in the orbit of $-5$, at times 0 and 8.
\end{example}
\begin{remark}
For any positive integer $h$, there are at most $h+1$ nonnegative integers $n$ for which $(|f^n(a)|,|f^{n+h}(a)|,|f^{n+2h}(a)|)$ is a Pythagorean triple.

Indeed, we divide the orbit of $a$ under $f$ into the following $h$ orbits under $f^h$.
\begin{align*}
&a,f^h(a),f^{2h}(a),\cdots\\
&f(a),f^{h+1}(a),f^{2h+1}(a),\cdots\\
&\hspace{25mm}\vdots\\
&f^{h-1}(a),f^{2h-1}(a),f^{3h-1}(a),\cdots
\end{align*}
Since $f^h$ also preserves congruences, Theorem~\ref{thm:two-occurrences} implies that a right triangle occurs at most twice in each sequence. Suppose that a right triangle occurs twice in each of two distinct sequences. By Theorem~\ref{thm:two-occurrences}, zero occurs between the first and second occurrences of a right triangle in each of these sequences. Thus, zero occurs at least twice in the original orbit. Hence there exist nonnegative integers $i<j$ such that
\begin{align*}
f^i(a)=f^j(a)=0.
\end{align*}
Then the orbit is periodic from time $i$ onward. Moreover, since a right triangle occurs after time $i$, periodicity implies that a right triangle occurs infinitely often. This contradicts the fact that a right triangle occurs at most twice in each sequence. Thus, among the $h$ sequences, at most one contains two occurrences of a right triangle, and each of the remaining sequences contains at most one. Therefore, the number of such times is at most $2+(h-1)=h+1$.
\end{remark}

\section{Affine maps with integer coefficients}

Corollary~\ref{thm:one-occurrence} concerns a single orbit. Here we fix an affine map $f$ and count the integer starting values that give a right triangle.

\begin{theorem}\label{thm:affine-absolute}
Let $f(x)=kx+\ell\in\mathbb Z[x]$. At most four integers $a$ make $(|a|,|f(a)|,|f^2(a)|)$ a Pythagorean triple. For a given $k$, some integer $\ell$ gives exactly four such integers $a$ if and only if the Pell equation
\begin{align*}
r^2-2t^2=-1
\end{align*}
has a positive integer solution $(r,t)$ with $r>1$ such that
\begin{align*}
k=r^2\qquad\text{or}\qquad k=-r^2-1.
\end{align*}
\end{theorem}
\begin{proof}
Suppose $(|a|,|f(a)|,|f^2(a)|)$ is a Pythagorean triple. Put $b\coloneqq f(a)$ and $c\coloneqq f^2(a)$. Then
\begin{align*}
c-b&=f(b)-f(a)=k(b-a),\\
c-a&=(c-b)+(b-a)=(k+1)(b-a).
\end{align*}
Since the three lengths are distinct, $k\neq0,-1$.

Put $d\coloneqq b-a$. By Lemma~\ref{lem:backward}, $d\mid a$, so $d\mid b$. Thus $B\coloneqq\frac bd$ is an integer and
\begin{align*}
(a,b,c)=(d(B-1),dB,d(B+k)).
\end{align*}
Hence $(|B-1|,|B|,|B+k|)$ is a Pythagorean triple. We consider three cases according to the position of the hypotenuse.

\begin{enumerate}\renewcommand{\labelenumi}{(\theenumi)}
\item If $|B+k|$ is the length of the hypotenuse, the Pythagorean identity gives
\begin{align*}
(B-1)^2+B^2&=(B+k)^2\\
\therefore B&=k+1\pm\sqrt{2k(k+1)}.
\end{align*}

\item If $|B-1|$ is the length of the hypotenuse, the Pythagorean identity gives
\begin{align*}
B^2+(B+k)^2&=(B-1)^2\\
\therefore B&=-k-1\pm\sqrt{2(k+1)}.
\end{align*}
\item If $|B|$ is the length of the hypotenuse, the Pythagorean identity gives
\begin{align*}
(B-1)^2+(B+k)^2&=B^2\\
\therefore B&=1-k\pm\sqrt{-2k}.
\end{align*}
\end{enumerate}

Case (3) is impossible for $k\geq1$, and case (2) is impossible for $k\leq-2$. Each case gives at most two values of $B$, so there are at most four for a fixed $k$.

Since $b=ka+\ell$, we have
\begin{align*}
\ell=b-ka=d\{B-k(B-1)\}.
\end{align*}
Here $B-k(B-1)\neq0$. Indeed, if $B=k(B-1)$, then $B-1\mid B$, so $|B-1|=1$. But a right triangle with positive integer sides cannot have a side of length 1. Thus
\begin{align*}
d=\frac{\ell}{B-k(B-1)}
\end{align*}
so each $B$ determines at most one starting value $a=d(B-1)$. This proves the first part.

\smallskip

We next find the slopes $k$ that allow four distinct starting values.

For $k=1$, cases (1) and (2) give $B\in\{-4,0,4\}$. For $k=-2$, cases (1) and (3) give $B\in\{-3,1,5\}$. If $B=0$ or $B=1$, one side has length zero. Thus each of these slopes allows at most two starting values.

From now on, assume $k\geq2$ or $k\leq-3$. Put
\begin{align*}
K\coloneqq
\begin{cases}
k & (k\geq2),\\
-k-1 & (k\leq-3)
\end{cases}
\end{align*}

\smallskip
\noindent\textbf{Necessity.}
Suppose some integer $\ell$ gives four distinct starting values. If $k\geq2$, each of (1) and (2) must have two distinct integer solutions. If $k\leq-3$, the same holds for (1) and (3). By the definition of $K$, the numbers
\begin{align*}
2K(K+1),\qquad 2(K+1)
\end{align*}
must both be squares.

Since $2(K+1)$ is an even square, we can write $2(K+1)=(2t)^2$ for a positive integer $t$. Also,
\begin{align*}
\sqrt K=\frac{\sqrt{2K(K+1)}}{2t}\in\mathbb Q.
\end{align*}
Since $K$ is an integer, $K=r^2$ for some positive integer $r$. Hence
\begin{align*}
2(r^2+1)&=(2t)^2\\
\therefore r^2-2t^2&=-1.
\end{align*}
Since $K\geq2$, we have $r>1$. The definition of $K$ gives $k=r^2$ or $k=-r^2-1$.

Note that $r>1$ implies $r\geq7$. Indeed, $(7,5)$ is the smallest positive integer solution of the Pell equation $r^2-2t^2=-1$ with $r>1$.

\smallskip
\noindent\textbf{Sufficiency.}
Conversely, let $r,t$ be positive integers satisfying $r^2-2t^2=-1$ with $r>1$, and let $k=r^2$ or $k=-r^2-1$.

First, we find all integers $B$ for which $(|B-1|,|B|,|B+k|)$ is a Pythagorean triple. Since $K=r^2$ in either case, we have
\begin{align*}
2K(K+1)=(2rt)^2,\qquad 2(K+1)=(2t)^2.
\end{align*}
Thus, among the quadratic equations (1), (2) and (3) in $B$, each of (1) and (2) has two distinct integer solutions if $k\geq2$, and each of (1) and (3) has two distinct integer solutions if $k\leq-3$.

For each of these integer solutions $B$, the integers $B-1,B,B+k$ are all nonzero. Indeed, if one of them were zero, the Pythagorean identity would imply that the other two have equal absolute values. Thus
\begin{alignat*}{3}
&B=1&&\quad\Longrightarrow\quad &&|k+1|=1,\\
&B=0&&\quad\Longrightarrow\quad &&|k|=1,\\
&B=-k&&\quad\Longrightarrow\quad &&|k+1|=|k|.
\end{alignat*}
However, none of these equalities holds when $k\geq2$ or $k\leq-3$. Moreover, since the position of the hypotenuse is uniquely determined for each $k$, no two different $B$'s give the same triple. Hence there are exactly four integers $B$ for which $(|B-1|,|B|,|B+k|)$ give distinct Pythagorean triples. Denote them by $B_1,B_2,B_3,B_4$.

Next, we use these four integers to construct four distinct initial values satisfying the condition for the same affine map. For each $i=1,2,3,4$, put
\begin{align*}
\ell_i\coloneqq B_i-k(B_i-1).
\end{align*}
Note that in the above proof of $B-k(B-1)\neq0$, we only used the fact that $(|B-1|,|B|,|B+k|)$ is a Pythagorean triple, without assuming that it actually occurs in an orbit. Thus, $\ell_i\neq0$ for each $i=1,2,3,4$. Hence, if we put
\begin{align*}
\ell\coloneqq\operatorname{lcm}(|\ell_1|,|\ell_2|,|\ell_3|,|\ell_4|),\qquad
d_i\coloneqq\frac{\ell}{\ell_i},
\end{align*}
then each $d_i$ is a nonzero integer. Let $f(x)\coloneqq kx+\ell$.
Since $\ell=d_i\{B_i-k(B_i-1)\}$, we have
\begin{align*}
d_i(B_i-1)\overset{f}{\longmapsto}d_iB_i
\overset{f}{\longmapsto}d_i(B_i+k)
\qquad(i=1,2,3,4).
\end{align*}
Therefore, setting $a_i\coloneqq d_i(B_i-1)$, we see that $(|a_i|,|f(a_i)|,|f^2(a_i)|)$ is a Pythagorean triple. Moreover, we have
\begin{align*}
B_i=\frac{f(a_i)}{f(a_i)-a_i}.
\end{align*}
Since $B_1,B_2,B_3,B_4$ are distinct, $a_1,a_2,a_3,a_4$ are also distinct. This proves sufficiency.
\end{proof}

\begin{example}
Let $r=t=1$ and $k=-r^2-1=-2$.
By the proof of Theorem~\ref{thm:affine-absolute},
there are at most two initial values satisfying the condition in this case.
In fact, taking $\ell=143$ and $f(x)=-2x+143$,
we obtain two such initial values.
\begin{align*}
44\overset{f}{\longmapsto}55\overset{f}{\longmapsto}33,\qquad
52\overset{f}{\longmapsto}39\overset{f}{\longmapsto}65.
\end{align*}
\end{example}
\begin{example}
Put $L\coloneqq\operatorname{lcm}(5711,1009,1969,2929)=33232913275199$ and $f(x)=49x-L$. Then
\begin{alignat*}{2}
\frac{119L}{5711}&\overset{f}{\longmapsto}\frac{120L}{5711}\overset{f}{\longmapsto}\frac{169L}{5711},\qquad
\frac{21L}{1009}&&\overset{f}{\longmapsto}\frac{20L}{1009}\overset{f}{\longmapsto}-\frac{29L}{1009},\\
\frac{41L}{1969}&\overset{f}{\longmapsto}\frac{40L}{1969}\overset{f}{\longmapsto}-\frac{9L}{1969},\qquad
\frac{61L}{2929}&&\overset{f}{\longmapsto}\frac{60L}{2929}\overset{f}{\longmapsto}\frac{11L}{2929}.
\end{alignat*}
This example is obtained by taking $(r,t)=(7,5)$ and $k=r^2=49$. Indeed, (1) and (2) in the proof of Theorem~\ref{thm:affine-absolute} give $B=120,-20,-40,-60$. The corresponding values of $B-49(B-1)$ are $-5711,1009,1969,2929$, respectively. We take $L$ to be the least common multiple of their absolute values and choose $\ell=-L$ so that all four initial values are positive.
\end{example}

\section{Orbits of integer-valued polynomials}

In Section~3, we used the fact that polynomials with integer coefficients preserve congruences to bound the number of right triangles in one orbit. Can we obtain a similar bound if we only require that the polynomial send integers to integers?

A polynomial with rational coefficients is \textbf{integer-valued} if it takes integer values at all integers. We write the set of all such polynomials as
\begin{align*}
\operatorname{Int}(\mathbb Z)\coloneqq
\{f\in\mathbb Q[x]\mid f(\mathbb Z)\subseteq\mathbb Z\}.
\end{align*}
Note that any polynomial that maps integers to integers must have rational coefficients.

An integer-valued polynomial need not preserve congruences. For example, $F(x)=x+1-3\binom{x-3}{2}$ is integer-valued and has the orbit $
3\overset{F}{\longmapsto}4
\overset{F}{\longmapsto}5
\overset{F}{\longmapsto}3$
of period 3. Since $F(3)=4$ and $F(5)=3$, $F$ does not preserve congruences, and the same right triangle occurs infinitely often in this orbit.

In this example, the same triple repeats because the orbit is periodic. We now require the orbit to be strictly increasing and the right triangles to be pairwise nonsimilar. The next theorem shows that even under these conditions we can choose both the starting value and the exact number of occurrences.

\begin{theorem}\label{thm:integer-valued}
For any integer $a$ and any positive integer $N$, there is an integer-valued polynomial $F$ such that the orbit of $a$ under $F$ is strictly increasing and 
\begin{align*}
(|F^n(a)|,|F^{n+1}(a)|,|F^{n+2}(a)|)
\end{align*}
is a Pythagorean triple for \textbf{exactly} $N$ nonnegative integers $n$, with no two of them being similar.
\end{theorem}
\begin{proof}
By the proof of Proposition \ref{prop:families} (1), there are infinitely many positive integers $u$ for which $(u,u+1,w)$ is a Pythagorean triple for some positive integer $w$. Thus, we can choose $N$ Pythagorean triples $(u_j,u_j+1,w_j)$ ($1\leq j\leq N$) such that
\begin{align*}
u_1>a^2,\qquad u_{j+1}>w_j^2\quad(1\leq j<N).
\end{align*}
Since the lengths of the two legs of each right triangle differ by 1, any two of these right triangles, if similar, must have a similarity ratio of 1. However, since the $u_j$ are distinct, no two of these right triangles are similar.

Now define a strictly increasing finite sequence $(b_i)_{i=0}^{3N}$ by setting $b_0\coloneqq a$ and
\begin{align*}
b_{3j-2}\coloneqq u_j,\qquad
b_{3j-1}\coloneqq u_j+1,\qquad
b_{3j}\coloneqq w_j
\end{align*}
for each $j=1,\ldots,N$.

First put $P_0(x)\coloneqq0$. For $i=0,\ldots,3N-1$, define
\begin{align*}
P_{i+1}(x)\coloneqq P_i(x)+\bigl(b_{i+1}-P_i(b_i)\bigr)\binom{x-a}{b_i-a}\in\operatorname{Int}(\mathbb Z).
\end{align*}
Then
\begin{align*}
P_{i+1}(b_i)&=b_{i+1},\\
P_{i+1}(b_j)&=P_i(b_j)\qquad(0\leq j<i).
\end{align*}
Thus $P(x)\coloneqq P_{3N}(x)$ satisfies
\begin{align*}
P(b_i)=b_{i+1}\qquad(0\leq i<3N).
\end{align*}

Next put $M\coloneqq b_{3N}=w_N$ and define
\begin{align*}
F(x)\coloneqq P(x)+\bigl(P(x)^2+x^2+1\bigr)\binom{x-a}{M-a}^2
\end{align*}
Then $F\in\operatorname{Int}(\mathbb Z)$ and $F(b_i)=P(b_i)=b_{i+1}$ for $i=0,\ldots,3N-1$. For every integer $x\geq M$, we have $\binom{x-a}{M-a}\geq1$, so
\begin{align*}
F(x)\geq P(x)+P(x)^2+x^2+1\geq x^2+1>2x.
\end{align*}
Hence the orbit of $a$ under $F$ is strictly increasing, and for each $j=1,\ldots,N$,
\begin{align*}
(F^{3j-2}(a),F^{3j-1}(a),F^{3j}(a))=(u_j,u_j+1,w_j).
\end{align*}

It remains to show that no right triangle occurs at any other time. First, $u_1>a^2$ gives
\begin{align*}
a^2+u_1^2<(u_1+1)^2
\end{align*}
so no right triangle occurs at time 0. For each $j=1,\ldots,N-1$, the inequality $u_{j+1}>w_j^2$ gives
\begin{align*}
(u_j+1)+w_j<u_{j+1},\qquad w_j^2+u_{j+1}^2<(u_{j+1}+1)^2.
\end{align*}
Thus no right triangle occurs at time $3j-1$ or $3j$.

Finally, if $n\geq3N-1$, then $F^{n+1}(a)\geq M$, so
\begin{align*}
F^{n+2}(a)>2F^{n+1}(a)>F^n(a)+F^{n+1}(a)
\end{align*}
This violates the triangle inequality. Hence right triangles occur at exactly the $N$ times $1,4,\ldots,3N-2$.
\end{proof}

\section{Areas of right triangles and congruent numbers}

A positive integer $D$ is called a \textbf{congruent number} if it is the area of a right triangle with rational side lengths. By clearing the denominators of the side lengths, we see that $D$ is a congruent number if and only if there exists a right triangle with integer side lengths and area $Dm^2$ for some positive integer $m$.

What restrictions are imposed on $D$ if we further require that such a right triangle occur in an orbit of a congruence-preserving map? In this section, we use a result of Bennett \cite{bennett-pyramid} to give a complete answer when $D$ is an odd prime.

\begin{theorem}\label{thm:prime-areas}
Let $p$ be an odd prime. There exist a congruence-preserving map $f\colon\mathbb Z\to\mathbb Z$, an integer $a$ and a positive integer $m$ such that
\begin{align*}
|a|,\quad |f(a)|,\quad |f^2(a)|
\end{align*}
are the side lengths of a right triangle of area $pm^2$ if and only if $p=5$ or $p=29$. Moreover, in each case, the similarity class of the right triangle is uniquely determined, and the ratios of the side lengths are given respectively by
\begin{align*}
9:40:41,\qquad 9801:48029800:48029801.
\end{align*}
\end{theorem}

\begin{proof}
By Bennett \cite[Corollary~2.3]{bennett-pyramid}, the equation
\begin{align*}
x(x+1)(x+2)=py^2
\end{align*}
has positive integer solutions only for $p=5,29$, and the respective solutions are $(x,y)=(8,12),(9800,180180)$. Thus, substituting $x=2t$ and $y=2s$, we see that the only positive integer solutions of the equation
\begin{align*}
t(t+1)(2t+1)=ps^2
\tag{3}\label{eq:prime-area}
\end{align*}
are $(p,t,s)=(5,4,6),(29,4900,90090)$.

Now suppose that $|a|,|f(a)|,|f^2(a)|$ are the side lengths of a right triangle of area $pm^2$. Put
\begin{align*}
g\coloneqq\gcd(a,f(a),f^2(a)),\qquad
(A,B,C)\coloneqq\left(\frac{|a|}{g},\frac{|f(a)|}{g},\frac{|f^2(a)|}{g}\right).
\end{align*}
Then $\gcd(A,B,C)=1$. Moreover, by Proposition~\ref{prop:realization}, we have $|f(a)-a|=g$. Hence $\frac{a}{g}$ and $\frac{f(a)}{g}$ are consecutive nonzero integers. Therefore, $|A-B|=1$.

Let $S$ be the area of the right triangle with side lengths $A,B,C$. Then $S=\frac{pm^2}{g^2}$. Since $S$ is an integer and $p$ is prime, we have $g\mid m$. Thus, putting $q\coloneqq\frac{m}{g}$, we obtain $S=pq^2$.

Following Proposition~\ref{prop:families}, we consider the following two cases.

\begin{enumerate}\renewcommand{\labelenumi}{(\theenumi)}
\item Suppose that $C$ is the length of the hypotenuse.

Put $u\coloneqq\min\{A,B\}$. Since $|A-B|=1$, we have
\begin{align*}
S=\frac{u(u+1)}{2}=pq^2.
\end{align*}
By the Pythagorean identity, we have
\begin{align*}
4S+1=u^2+(u+1)^2=C^2,\qquad
8S+1=(2u+1)^2.
\end{align*}
It follows that
\begin{align*}
4S(4S+1)(8S+1)=p\bigl(2qC(2u+1)\bigr)^2.
\end{align*}
Hence $(t,s)=(4S,2qC(2u+1))$ is a positive integer solution of \eqref{eq:prime-area}. However, since $t=4pq^2$, we have $p\mid t$. This contradicts the fact that $5\nmid4$ and $29\nmid4900$.

\item Suppose that either $A$ or $B$ is the length of the hypotenuse.

By Proposition~\ref{prop:families}(2), there exists a positive integer $t$ such that
\begin{align*}
\{A,B\}=\{2t(t+1),2t(t+1)+1\},\qquad
C=2t+1.
\end{align*}
Thus,
\begin{align*}
S=\frac{2t(t+1)\cdot(2t+1)}{2}=t(t+1)(2t+1)=pq^2.
\end{align*}
Hence $(t,q)$ is a positive integer solution of \eqref{eq:prime-area}. Therefore, the only possibilities are $(p,t,q)=(5,4,6),(29,4900,90090)$. Substituting each value of $t$ and arranging the side lengths in increasing order, we obtain $(9,40,41)$ and $(9801,48029800,48029801)$, respectively.
\end{enumerate}

Conversely, let $(p,t,s)$ be either $(5,4,6)$ or $(29,4900,90090)$. Put $a\coloneqq2t(t+1)$ and consider the affine map with integer coefficients
\begin{align*}
f(x)\coloneqq a+1-2t^2(x-a).
\end{align*}
Then $f$ preserves congruences, and we have
\begin{align*}
a\overset{f}{\longmapsto}a+1
\overset{f}{\longmapsto}2t+1.
\end{align*}
Since
\begin{align*}
(a+1)^2-a^2=2a+1=(2t+1)^2,
\end{align*}
the triple $(a,f(a),f^2(a))$ is a Pythagorean triple.
Moreover, the area of this right triangle is
\begin{align*}
\frac{a(2t+1)}{2}=t(t+1)(2t+1)=ps^2.
\end{align*}
Thus, taking $m=s$ proves sufficiency.
\end{proof}

\bigskip
\noindent
Graduate School of Education, Waseda University, Tokyo, Japan\\
\textit{E-mail address:} \texttt{karate.damasii0916@gmail.com}

\begin{thebibliography}{9}
%\bibitem{bennett}M. A. Bennett, \emph{On consecutive integers of the form $ax^2$, $by^2$ and $cz^2$}, \textit{Acta Arith.} \textbf{88} (1999), no.~4, 363--370.
\bibitem{bennett-pyramid}
M. A. Bennett, \emph{Lucas' square pyramid problem revisited}, \textit{Acta Arith.} \textbf{105} (2002), no. 4, 341--347.
\bibitem{fibonacci}
A. B\'erczes, L. Hajdu, F. Luca, I. Pink, L. Szalay, \emph{On Fibonacci triangles}, preprint, arXiv:2612.04719, 2026.
\bibitem{congruence-preservation}
P. C\'egielski, S. Grigorieff, I. Guessarian, \emph{Arithmetical congruence preservation: from finite to infinite}, in Fields of Logic and Computation II, Lecture Notes in Computer Science, vol.~9300, Springer, Cham, 2015, pp.~210--225.
%\bibitem{chan}S. Chan, \emph{Integral points on the congruent number curve}, \textit{Trans. Amer. Math. Soc.} \textbf{375} (2022), no. 9, 6675--6700.
%\bibitem{samuel}P. Samuel, \emph{R\'esultats \'el\'ementaires sur certaines \'equations diophantiennes}, J. Th\'eor. Nombres Bordeaux \textbf{14} (2002), 629--646.
%\bibitem{AEC}J. H. Silverman, \textit{The Arithmetic of Elliptic Curves}, 2nd ed., Graduate Texts in Mathematics 106, Springer, 2009.
\end{thebibliography}
\end{document}